\documentclass[11pt]{extarticle}
\usepackage[T1]{fontenc}
\usepackage[margin=1in]{geometry}
\usepackage{amsmath,amssymb,amsthm,mathtools,times}
\usepackage{tikz,float}
\usetikzlibrary{arrows.meta}
\definecolor{polarblue}{HTML}{236B99}
\definecolor{polarred}{HTML}{C62828}
\definecolor{polarorange}{HTML}{C66B1B}
\definecolor{polargreen}{HTML}{167C68}
\usepackage[colorlinks=true,linkcolor=blue,citecolor=blue,urlcolor=blue]{hyperref}

\allowdisplaybreaks[1]
\numberwithin{equation}{section}
\numberwithin{figure}{section}
\newtheorem*{theorem}{Main theorem}
\newtheorem{lemma}{Lemma}[section]
\newtheorem{proposition}[lemma]{Proposition}
\newtheorem{corollary}[lemma]{Corollary}
\newtheorem{comparison}[lemma]{Theorem}
\theoremstyle{definition}
\newtheorem{definition}[lemma]{Definition}
\theoremstyle{plain}

\newcommand{\ga}{\gamma}
\newcommand{\bbS}{\mathbb S}
\newcommand{\HH}{\mathbb{H}}
\newcommand{\bbR}{\mathbb R}
\newcommand{\bx}{\mathbf x}
\newcommand{\by}{\mathbf y}
\newcommand{\bz}{\mathbf z}
\newcommand{\bu}{\mathbf u}
\newcommand{\bv}{\mathbf v}
\newcommand{\E}{\mathcal E}
\newcommand{\G}{\mathcal G}
\newcommand{\C}{\mathcal C}
\newcommand{\id}{\mathrm{id}}
\newcommand{\lr}{\bigl}
\newcommand{\gr}{\bigr}
\newcommand{\beq}{\begin{equation}}
\newcommand{\eeq}{\end{equation}}

\title{Global Optimality of Normalized Linear Maps\\ Between Geodesic Spheres}

\author{%
Trinh T. Nguyen\thanks{\raggedright School of Mathematical Sciences, Shanghai Jiao Tong
University, Shanghai, China. Email:~\href{mailto:q0004349@sjtu.edu.cn}{\texttt{q0004349@sjtu.edu.cn}}.}}

\hypersetup{
pdftitle={Global Optimality of Normalized Linear Maps Between Geodesic Spheres},
pdfauthor={Trinh T. Nguyen}
}

\date{\today}

\begin{document}
\maketitle

\begin{abstract}
We study the quadratic Gromov--Wasserstein distance between spheres equipped with geodesic distances. Let $n\ge m\ge1$. For every matrix   $W\in\mathbb R^{(m+1)\times(n+1)}$ such that $WW^{\mathsf T}$ is positive definite, we prove that the normalized linear map
$T_W(\bx)=W\bx/|W\bx|$ induces a globally optimal coupling between the
uniform measure $\sigma_n$ on $\mathbb S^n$ and its image measure
$\nu_W=(T_W)_\#\sigma_n$ on $\mathbb S^m$. When
$WW^{\mathsf T}$ is a positive multiple of the identity, this answers an open question of Arya et al.~\cite{AAC}. The key idea is to express the distance correlation in terms of the average distance energy of the preimages of hemispheres. We then use successive polarizations to show that hemispheres minimize this energy among all sets of measure $\tfrac12$.

\end{abstract}

\section{Introduction}\label{sec:introduction}
The Gromov--Wasserstein (GW) distance measures how closely the
internal distances of two metric measure spaces can be matched
by a coupling of their probability measures \cite{M11}.
It is defined by minimizing a distortion functional over all
such couplings. Since this functional uses only distances
within each space, the underlying spaces
may therefore have different dimensions or geometric structures.
Applications include the alignment of word embeddings
\cite{AJ18}, the integration of single-cell multi-omics data
\cite{DSSNS22}, shape comparison and barycenter computation
\cite{PCS16}, and dimension reduction and clustering
\cite{MP25,VA25}.

\paragraph{Quadratic Gromov--Wasserstein distance on spheres.}
Let $n\ge m\ge1$. On each unit sphere
$\bbS^k\subset\bbR^{k+1}$, let $\sigma_k$ denote normalized area
measure and let
\[
d_k(\bx,\bx')=\arccos(\bx\cdot \bx')
\]
be the geodesic distance. We write $(\bbS^k,\mu)$ for the metric
measure space with underlying sphere $\bbS^k$, metric $d_k$, and measure $\mu$.

Let $\Pi(\sigma_n,\nu)$ be the set of Borel probability measures
on $\bbS^n\times\bbS^m$ with these marginals. Thus a coupling
$\ga$ satisfies
$\ga(A\times\bbS^m)=\sigma_n(A)$ and
$\ga(\bbS^n\times B)=\nu(B)$ for all Borel sets
$A\subset\bbS^n$ and $B\subset\bbS^m$. The $(2,1)$-distortion
is defined by (see \cite{AAC})
\beq\label{ran-968}
\G_{2,1}(\ga)
=\iint_{(\bbS^n\times\bbS^m)^2}
|d_n(\bx,\bx')-d_m(\by,\by')|^2
\,d\ga(\bx,\by)\,d\ga(\bx',\by').
\eeq
The quadratic Gromov--Wasserstein distance is
\beq\label{ran-101}
d_{\mathrm{GW},2,1}\lr((\bbS^n,\sigma_n),(\bbS^m,\nu)\gr)
=\frac12\inf_{\ga\in\Pi(\sigma_n,\nu)}
\sqrt{\G_{2,1}(\ga)}.
\eeq

\paragraph{Quadratic Gromov--Monge distance.}
A Borel map $T:(\bbS^n,\sigma_n)\to(\bbS^m,\nu)$ induces the coupling
\beq\label{ran-533}
\ga_T=(\id,T)_\#\sigma_n.
\eeq
Here $\#$ denotes pushforward. These definitions give
\[
\ga_T\in\Pi(\sigma_n,\nu)
\quad\Longleftrightarrow\quad T_\#\sigma_n=\nu,
\]
where $T_\#\sigma_n(B)=\sigma_n(T^{-1}(B))$ for every Borel
set $B\subset\bbS^m$. Restricting \eqref{ran-101} to map-induced
couplings gives the quadratic Gromov--Monge (GM) distance
\beq\label{ran-585}
\begin{aligned}
&d_{\mathrm{GM},2}\lr((\bbS^n,\sigma_n),(\bbS^m,\nu)\gr)=\frac12\inf_{T_\#\sigma_n=\nu}
\sqrt{\G_{2,1}(\ga_T)}\\
&\quad=\frac12\inf_{T_\#\sigma_n=\nu}
\left(\iint_{\bbS^n\times\bbS^n}
|d_n(\bx,\bx')-d_m(T(\bx),T(\bx'))|^2
\,d\sigma_n(\bx)\,d\sigma_n(\bx')\right)^{1/2}.
\end{aligned}
\eeq
M\'emoli and Needham \cite{MN24} proved equivalence of the GW
and GM distances for non-atomic metric measure spaces with finite
distance moments. In particular, for the spheres and measures
considered here, computing the GW distance is equivalent to finding
a map $T:(\bbS^n,\sigma_n)\to(\bbS^m,\nu)$ with $T_\#\sigma_n=\nu$ that minimizes
the mean squared distortion of geodesic distances. In other words, we seek a map $T:(\bbS^n,\sigma_n)\to(\bbS^m,\nu)$ such that
\beq\label{ran-684}
d_m(T(\bx),T(\bx'))\approx d_n(\bx,\bx'),\qquad T_\#\sigma_n=\nu.
\eeq
When $n>m$, we can think of \eqref{ran-684} as a form of data
compression: the map represents
high-dimensional spherical data on a lower-dimensional sphere while
preserving pairwise geodesic distances as closely as possible.
Spherical geometry also arises in RMSNorm \cite{ZS19} and unit-norm
representations in contrastive learning \cite{WI20}.
See also \cite{KPR24,NPDNV26,NNPDNV26} for related work on token
embeddings on spheres.

\paragraph{Normalized linear maps.}
Let $W\in\bbR^{(m+1)\times(n+1)}$, and assume that
$\Sigma:=WW^{\mathsf T}\in\bbR^{(m+1)\times(m+1)}$ is positive definite.
We define
\beq\label{ran-205}
T_W(\bx)=\frac{W\bx}{|W\bx|},
\qquad
\nu_W=(T_W)_\#\sigma_n,
\qquad
\ga_W=(\id,T_W)_\#\sigma_n.
\eeq
The map is defined outside a $\sigma_n$-null set.
In particular, $\ga_W\in\Pi(\sigma_n,\nu_W)$.
For $\bz\in\bbR^{m+1}$, we have
\[
\bz^{\mathsf T}\Sigma\bz=|W^{\mathsf T}\bz|^2.
\]
In particular, $\bz^{\mathsf T}\Sigma\bz>0$ for $\bz\in \bbS^m$. 
The measure $\nu_W$ has density
\beq\label{ran-482}
\frac{d\nu_W}{d\sigma_m}(\bz)
=\frac{1}{\sqrt{\det\Sigma}}\,
\lr(\bz^{\mathsf T}\Sigma^{-1}\bz\gr)^{-(m+1)/2}.
\eeq
These measures are exactly the angular central Gaussian distributions
\cite{Tyler87}. We give a self-contained derivation of
\eqref{ran-482} in Lemma~\ref{ran-711}. 
One can also see that also shows that \beq\label{ran-936}
\nu_W=\sigma_m
\quad\Longleftrightarrow\quad
WW^{\mathsf T}=cI_{m+1}\quad\text{for some }c>0,
\eeq
(see Lemma~\ref{ran-711}).
\paragraph{Equatorial maps and the uniform case.}
Taking $W=[I_{m+1}\ \ 0]$ gives the equatorial map and coupling
\beq\label{ran-802}
e(\bx)=\frac{(x_1,\ldots,x_{m+1})}
{\sqrt{x_1^2+\cdots+x_{m+1}^2}},
\qquad
\ga_e=(\id,e)_\#\sigma_n.
\eeq
Rotational invariance gives $e_\#\sigma_n=\sigma_m$.
More generally, condition \eqref{ran-936} says that the rows of
$W$ are mutually orthogonal and have the same positive length;
the resulting maps are equatorial maps composed with orthogonal
transformations of the source and target.

For spheres equipped with Euclidean distances and uniform measures,
Arya et al.~\cite{AAC} proved that the equatorial coupling is optimal
for $d_{\mathrm{GW},p,q}$ at $(p,q)=(4,2)$, where, for
$1\le p,q<\infty$,
\[
d_{\mathrm{GW},p,q}(X,Y)
=\frac12\inf_{\ga\in\Pi(\mu_X,\mu_Y)}
\left(\iint_{(X\times Y)^2}
|d_X(x,x')^q-d_Y(y,y')^q|^{p/q}
\,d\ga(x,y)\,d\ga(x',y')\right)^{1/p}.
\]
Here $(X,d_X,\mu_X)$ and $(Y,d_Y,\mu_Y)$ are compact metric measure
spaces, and $\Pi(\mu_X,\mu_Y)$ denotes the set of couplings of
$\mu_X$ and $\mu_Y$.
They then asked whether equatorial optimality holds
for spheres with geodesic distances:

\paragraph{Question (\cite{AAC}).}
\emph{Are there exponents $p,q\in[1,\infty]$ for which the
equatorial coupling is optimal between spheres equipped with their
geodesic distances and uniform probability measures?}

We answer this question for $(p,q)=(2,1)$ as a consequence of a
more general result: every normalized linear map $T_W$ with
$WW^{\mathsf T}$ positive definite is globally optimal between
$\sigma_n$ and $\nu_W$.

\paragraph{Related results.}
For results on the existence and structure of optimal
Gromov--Wasserstein couplings with inner product or squared
Euclidean distance costs, see \cite{DLV25}.
Sturm \cite{Sturm23} studies the geometry and gradient flows of the
space of metric measure spaces equipped with the $L^2$-distortion
distance.  Zhang et al.\ \cite{ZGMS24} derive dual formulations and establish
empirical convergence rates for quadratic Gromov--Wasserstein
distances and their entropic regularizations between probability
measures on Euclidean spaces.  For squared Euclidean ground costs, the Gromov--Wasserstein problem
between Gaussian measures admits explicit solutions when restricted
to jointly Gaussian couplings \cite{DDS22}.
Sphere comparison has also been studied for the Gromov--Hausdorff
distance through explicit optimal correspondences \cite{LMS23}.

\section{Main result}\label{sec:main-result}

For $k\ge1$ and a Borel probability measure $\nu$ on $\bbS^m$,
we define the second moments
\beq\label{ran-874}
\begin{aligned}
M_k&=\iint_{\bbS^k\times\bbS^k}d_k(\bx,\bx')^2
\,d\sigma_k(\bx)\,d\sigma_k(\bx'),\\
M(\nu)&=\iint_{\bbS^m\times\bbS^m}d_m(\by,\by')^2
\,d\nu(\by)\,d\nu(\by').
\end{aligned}
\eeq
In particular, $M(\sigma_m)=M_m$.

\begin{theorem}[Global optimality of normalized linear maps]
Let $n\ge m\ge1$, and let $W\in\bbR^{(m+1)\times(n+1)}$
be such that $\Sigma=WW^{\mathsf T}$ is positive definite.
We define $T_W$, $\nu_W$, and $\ga_W$ by \eqref{ran-205}.
The coupling $\ga_W$ globally minimizes the $(2,1)$-distortion over
$\Pi(\sigma_n,\nu_W)$, and
\beq\label{ran-648}
\begin{aligned}
d_{\mathrm{GW},2,1}\lr((\bbS^n,\sigma_n),(\bbS^m,\nu_W)\gr)
&=d_{\mathrm{GM},2}\lr((\bbS^n,\sigma_n),(\bbS^m,\nu_W)\gr)\\
&=\frac12\sqrt{M(\nu_W)-M_n}.
\end{aligned}
\eeq
In particular, $\G_{2,1}(\ga_W)=M(\nu_W)-M_n$.
\end{theorem}

\begin{corollary}[Uniform target and equatorial optimality]
\label{ran-490}
Let $n\ge m\ge1$ and $W\in\bbR^{(m+1)\times(n+1)}$.
If $WW^{\mathsf T}=cI_{m+1}$ for some
$c>0$, then $\nu_W=\sigma_m$ and $\ga_W$ is globally optimal
over $\Pi(\sigma_n,\sigma_m)$. \beq\label{ran-551}
\begin{aligned}
d_{\mathrm{GW},2,1}\lr((\bbS^n,\sigma_n),(\bbS^m,\sigma_m)\gr)
&=d_{\mathrm{GM},2}\lr((\bbS^n,\sigma_n),(\bbS^m,\sigma_m)\gr)=\frac12\sqrt{M_m-M_n}.
\end{aligned}
\eeq
\end{corollary}

\begin{proof}
Since $\nu_W=\sigma_m$ by \eqref{ran-936}, the claim follows from the main theorem.
\end{proof}

\section{Ideas of the Proof}\label{sec:ideas}

We fix $n\ge m\ge1$ and a matrix $W$ such that
$\Sigma=WW^{\mathsf T}$ is positive definite. The main theorem asserts
that the coupling $\ga_W$ from \eqref{ran-205} is globally optimal
and that its squared distortion is $M(\nu_W)-M_n$.
Thus the conclusion \eqref{ran-648} reduces to the identity
\[
\inf_{\ga\in\Pi(\sigma_n,\nu_W)}\G_{2,1}(\ga)
=\G_{2,1}(\ga_W)=M(\nu_W)-M_n.
\]
We must compare $\ga_W$ with arbitrary couplings and obtain a bound
that is attained by $T_W$. We first reduce the minimization to maps,
then express the correlation in terms of the energies of hemisphere
preimages. It remains to find a single map for which all these energies
attain their minimum.

The first reduction follows from the theorem of M\'emoli and Needham
\cite[Theorem~3.2]{MN24}. In our setting, their comparison
theorem gives
\[
\inf_{\ga\in\Pi(\sigma_n,\nu_W)}\G_{2,1}(\ga)=
\inf_{T_\#\sigma_n=\nu_W}\G_{2,1}(\ga_T).
\]
The required full  support and non-atomicity of $\nu_W$ follow from
the smooth positive density \eqref{ran-482}; Lemma~\ref{ran-711}
derives this classical  angular central Gaussian density
\cite{Tyler87} by normalizing  a Gaussian vector with covariance
$\Sigma$.  Now we want to find $T$ minimizing 
\beq\label{ran-251}
\begin{aligned}
\G_{2,1}(\ga_T)
&=\iint_{\bbS^n\times\bbS^n}
\lr(d_n(\bx,\bx')-d_m(T(\bx),T(\bx'))\gr)^2
\,d\sigma_n(\bx)\,d\sigma_n(\bx')\\
&=M_n+M(\nu_W)-2\C(\ga_T),
\end{aligned}
\eeq
where the correlation functional is defined by
\beq\label{ran-440}
\C(\ga_T)=\iint_{\bbS^n\times\bbS^n}
d_n(\bx,\bx')d_m(T(\bx),T(\bx'))
\,d\sigma_n(\bx)\,d\sigma_n(\bx').
\eeq
The desired optimality therefore reduces to
$\C(\ga_T)\le\C(\ga_W)=M_n$, which is the conclusion of
Proposition~\ref{prop:optimal-correlation}.
The correlation in \eqref{ran-440} is the average of the product of
source and target distances when $\bx$ and $\bx'$ are drawn
independently from $\sigma_n$. 

Our next step is inspired by the work
of Bilyk, Dai, and Matzke \cite{BDM}, who relate the average geodesic
distance to the squared $L^2$ hemisphere discrepancy (see also
\cite{LOW26} for a related problem).
For $k\ge1$ and $\bv\in\bbS^k$, we write
\beq\label{ran-519}
\HH_{\bv}=\{\bu\in\bbS^k:\bu\cdot\bv>0\}.
\eeq
Their hemisphere version of Stolarsky's principle
\cite{BDM} states that every Borel probability measure
$\mu$ on $\bbS^m$ satisfies
\beq\label{ran-243}
\underbrace{\iint_{\bbS^m\times\bbS^m}
d_m(\by,\by')\,d\mu(\by)\,d\mu(\by')}
_{\text{Average geodesic distance}}
=\frac\pi2-2\pi
\underbrace{\int_{\bbS^m}
\lr(\mu(\HH_{\bv})-\frac12\gr)^2\,d\sigma_m(\bv)}
_{\text{Squared }L^2\text{ hemisphere discrepancy}}.
\eeq
The integral on the right measures the mean squared deviation of
hemisphere masses from $1/2$. Thus the identity expresses an average
pairwise distance in terms of an integral over hemispheres. We give a self-contained proof of \eqref{ran-243} in Lemma~\ref{ran-628}. 

Using the ideas above, we express  the correlation functional in terms of the distance energies of hemisphere preimages:
\[
\C(\ga_T)=\frac{\pi^2}{2}
-2\pi\underbrace{\int_{\bbS^m}\E_n\bigl(T^{-1}(\HH_{\bv})\bigr)\,d\sigma_m(\bv)}
_{\text{Average distance energy of the preimages}}.
\]
where 
\beq\label{ran-302}
\E_n(A)=\iint_{A\times A}d_n(\bx,\bx')
\,d\sigma_n(\bx)\,d\sigma_n(\bx').
\eeq
See Proposition~\ref{prop:hemisphere-correlation} for a detailed proof
of the correlation identity.

We are thus led to prove
\beq\label{ran-824}
\E_n(A)\ge\E_n(\HH)
\qquad\text{if }\sigma_n(A)=\frac12.
\eeq
Here $A\subset\bbS^n$ is a Borel set and
$\HH\subset\bbS^n$ is any hemisphere.
To this end, we use the spherical form of the Riesz rearrangement
inequality \cite{Riesz30,BS};
see also Lemma~\ref{ran-672} in the appendix. The key ideas are that if $A$ occupies half of $\mathbb S^n$ and it is not a hemisphere, we can perform a sequence of polarizations to move $A$ to a hemisphere. 
At the same time, since $T_W^{-1}$ maps hemisphere to hemispheres, the function $\C(\gamma_T)$ achieves the maximum at $T=T_W$.
\section{Proof of the main theorem}\label{sec:proof-main}

Our first step is to reduce the minimization over couplings to finding
an optimal Borel map $T:\bbS^n\to\bbS^m$ with $T_\#\sigma_n=\nu_W$.
To this end, we use the following form of the M\'emoli--Needham
comparison theorem for compact metric measure spaces, with the
normalizations in \eqref{ran-101} and \eqref{ran-585}.

\begin{comparison}[M\'emoli--Needham {\cite[Theorem~3.2]{MN24}}]
\label{thm:gw-gm}
Let $(X,d_X,\mu_X)$ and $(Y,d_Y,\mu_Y)$ be compact metric measure
spaces with fully supported, non-atomic Borel probability measures.
These spaces satisfy, for every $1\le p<\infty$,
\beq\label{ran-966}
d_{\mathrm{GW},p,1}(X,Y)=d_{\mathrm{GM},p}(X,Y).
\eeq
\end{comparison}

We record the density of the angular central Gaussian measures
$\nu_W$ and their masses on hemispheres.
\begin{lemma}[Distribution of normalized linear images]\label{ran-711}
Let $n\ge m\ge1$, and let $W\in\bbR^{(m+1)\times(n+1)}$
be such that $\Sigma=WW^{\mathsf T}$ is positive definite. The map
\[
T_W(\bx)=\frac{W\bx}{|W\bx|}
\]
has the following properties.
\begin{enumerate}
\renewcommand{\theenumi}{\roman{enumi}}
\renewcommand{\labelenumi}{(\theenumi)}
\setlength{\itemsep}{6pt}
\item\label{ran-127}
The map $T_W$ is defined outside the $\sigma_n$-null set
$\ker W\cap\bbS^n$.

\item\label{ran-238}
The measure $\nu_W=(T_W)_\#\sigma_n$ has the smooth, strictly
positive density \eqref{ran-482}. In particular, $\nu_W$ is fully
supported and non-atomic.

\item\label{ran-349}
For every $\bv\in\bbS^m$, the inverse image $T_W^{-1}(\HH_{\bv})$
agrees up to a $\sigma_n$-null set with the hemisphere in
\eqref{ran-731}. Consequently, $\nu_W(\HH_{\bv})=\frac12$.

\item\label{ran-460}
The measure $\nu_W$ equals $\sigma_m$ if and only if
$WW^{\mathsf T}=cI_{m+1}$ for some $c>0$.
\end{enumerate}
\end{lemma}

\begin{proof}
First, we show that $T_W$ is defined outside a $\sigma_n$-null set,
as asserted in part~(\ref{ran-127}). We take a standard Gaussian
vector $\mathbf G\sim N(0,I_{n+1})$. Its density depends only on
$|\mathbf G|$, so its direction $\mathbf G/|\mathbf G|$ has a
rotation-invariant probability law on $\bbS^n$. Hence
$\mathbf G/|\mathbf G|\sim\sigma_n$.
Since $W$ is linear, we have $W\mathbf G\sim N(0,\Sigma)$. Consequently,
\[
\sigma_n(\ker W\cap\bbS^n)
=\mathbb P\left(W\frac{\mathbf G}{|\mathbf G|}=0\right)
=\mathbb P(W\mathbf G=0)=0.
\]
This proves part~(\ref{ran-127}).
We now prove the density formula and the measure properties in
part~(\ref{ran-238}). Set $\mathbf Z=W\mathbf G$ and
$\mathbf Y=\mathbf Z/|\mathbf Z|$, which is defined almost surely
by part~(\ref{ran-127}). Since $\mathbf G/|\mathbf G|\sim\sigma_n$,
the definition $\nu_W=(T_W)_\#\sigma_n$ gives
\[
T_W\left(\frac{\mathbf G}{|\mathbf G|}\right)
=\frac{W\mathbf G}{|W\mathbf G|}=\mathbf Y\sim\nu_W.
\]
Thus $\mathbf Z$ is a Gaussian vector in $\bbR^{m+1}$, whereas
$\mathbf Y$ records only its direction on $\bbS^m$.
The density of $\mathbf Z$ with respect to Lebesgue measure is
\[
f(\bz)=
\frac{e^{-\bz^{\mathsf T}\Sigma^{-1}\bz/2}}
{(2\pi)^{(m+1)/2}\sqrt{\det\Sigma}},
\qquad \bz\in\bbR^{m+1}.
\]
In particular, $\mathbb P(\mathbf Z\in D)=\int_D f(\bz)\,d\bz$
for every Borel set $D\subset\bbR^{m+1}$.

To compute the probability that $\mathbf Y$ belongs to a Borel set
$B\subset\bbS^m$, equivalently that $\mathbf Z$ lies in the cone
$\{r\by:r>0,\ \by\in B\}$, we use polar coordinates $\bz=r\by$, for which
\[
d\bz=|\bbS^m|\,r^m\,dr\,d\sigma_m(\by).
\]
We have
\[
\begin{aligned}
\nu_W(B)
&=\mathbb P(\mathbf Y\in B)
=\int_{\{r\by:r>0,\ \by\in B\}}f(\bz)\,d\bz=\int_B\left[|\bbS^m|\int_0^\infty
f(r\by)r^m\,dr\right]d\sigma_m(\by).
\end{aligned}
\]
Since this holds for every Borel set $B$, the expression in brackets
is the density of $\nu_W$ relative to $\sigma_m$. Hence
\[
\frac{d\nu_W}{d\sigma_m}(\by)
=\frac{|\bbS^m|}{(2\pi)^{(m+1)/2}\sqrt{\det\Sigma}}
\int_0^\infty e^{-r^2\by^{\mathsf T}\Sigma^{-1}\by/2}r^m\,dr.
\]
To determine the constant, we apply the same polar-coordinate
formula to the standard Gaussian density in $\bbR^{m+1}$.
Its integral is one, so
\[
\frac{|\bbS^m|}{(2\pi)^{(m+1)/2}}
\int_0^\infty e^{-r^2/2}r^m\,dr=1.
\]
Substituting this identity and then setting
$s=r\sqrt{\by^{\mathsf T}\Sigma^{-1}\by}$, we obtain
\[
\begin{aligned}
\frac{d\nu_W}{d\sigma_m}(\by)
&=\frac{1}{\sqrt{\det\Sigma}}\,
\frac{\displaystyle\int_0^\infty
 e^{-r^2\by^{\mathsf T}\Sigma^{-1}\by/2}r^m\,dr}
{\displaystyle\int_0^\infty e^{-r^2/2}r^m\,dr}=\frac{\lr(\by^{\mathsf T}\Sigma^{-1}\by\gr)^{-(m+1)/2}}
{\sqrt{\det\Sigma}}.
\end{aligned}
\]
This proves \eqref{ran-482}. When $\Sigma=I_{m+1}$, the density
is one because $|\by|=1$, recovering the uniform measure $\sigma_m$.
For every positive definite $\Sigma$, the density is smooth and
strictly positive, so $\nu_W$ is fully supported and non-atomic.
This proves part~(\ref{ran-238}).

\medskip
We next prove the hemisphere assertions in part~(\ref{ran-349})
by determining the sign of $T_W(\bx)\cdot\bv$. For $\bv\in\bbS^m$, positive definiteness
gives $|W^{\mathsf T}\bv|^2=\bv^{\mathsf T}\Sigma\bv>0$.
For $\bx\notin\ker W$, we have
\beq\label{ran-731}
T_W(\bx)\in \HH_{\bv}
\iff\frac{(W\bx)\cdot\bv}{|W\bx|}>0
\iff\bx\cdot W^{\mathsf T}\bv>0.
\eeq
Thus \eqref{ran-731} holds up to a $\sigma_n$-null set. The
definition of the pushforward gives
\[
\nu_W(\HH_{\bv})
=\sigma_n\lr(\{\bx\in\bbS^n:
\bx\cdot W^{\mathsf T}\bv>0\}\gr)
=\frac12.
\]

This proves part~(\ref{ran-349}).

\medskip
Finally, we prove the uniformity criterion in part~(\ref{ran-460}).
Continuity of the density gives \eqref{ran-936} as follows:
\[
\begin{aligned}
\nu_W=\sigma_m
&\underset{\eqref{ran-482}}{\iff}
\by^{\mathsf T}\Sigma^{-1}\by
=(\det\Sigma)^{-1/(m+1)}
\quad\text{for every }\by\in\bbS^m\\
&\iff\Sigma=(\det\Sigma)^{1/(m+1)}I_{m+1}\\
&\iff\Sigma=cI_{m+1}\quad\text{for some }c>0.
\end{aligned}
\]
The second equivalence follows by evaluating the quadratic form at
unit eigenvectors of $\Sigma$. This proves part~(\ref{ran-460}) and
completes the proof.
\end{proof}

The above lemma shows that $\nu_W$ is a fully supported, non-atomic
Borel probability measure. Since spheres are compact and
$\sigma_n$ has the same properties, the hypotheses of
Theorem~\ref{thm:gw-gm} are satisfied. Applying it with $p=2$, we obtain
\[
d_{\mathrm{GW},2,1}\lr((\bbS^n,\sigma_n),(\bbS^m,\nu_W)\gr)
=d_{\mathrm{GM},2}\lr((\bbS^n,\sigma_n),(\bbS^m,\nu_W)\gr).
\]
It therefore suffices to show that $T_W$ minimizes the distortion
among all Borel maps $T$ with $T_\#\sigma_n=\nu_W$.

We fix $W$ and a Borel map
$T:(\bbS^n,\sigma_n)\to(\bbS^m,\nu_W)$ with
$T_\#\sigma_n=\nu_W$. The prescribed marginals give the identities
\[
\iint_{\bbS^n\times\bbS^n}d_n(\bx,\bx')^2
\,d\sigma_n(\bx)\,d\sigma_n(\bx')=M_n,
\]
\[
\begin{aligned}
&\iint_{\bbS^n\times\bbS^n}d_m(T(\bx),T(\bx'))^2
\,d\sigma_n(\bx)\,d\sigma_n(\bx')\\
&\quad=\iint_{\bbS^m\times\bbS^m}d_m(\by,\by')^2
\,d\nu_W(\by)\,d\nu_W(\by')=M(\nu_W).
\end{aligned}
\]
We expand the square in the distortion and use these identities to obtain
\[
\G_{2,1}(\ga_T)
\underset{\eqref{ran-251}}{=}M_n+M(\nu_W)-2\C(\ga_T).
\]
It remains to prove $\C(\ga_T)\le\C(\ga_W)=M_n$.

\begin{proposition}[Hemisphere correlation identity]
\label{prop:hemisphere-correlation}
Let $n,m\ge1$, let $\nu$ be a Borel probability measure on $\bbS^m$,
and let $T:\bbS^n\to\bbS^m$ be a Borel map with
$T_\#\sigma_n=\nu$.
Set $\ga_T=(\id,T)_\#\sigma_n$ and
$A_{\bv}=T^{-1}(\HH_{\bv})$ for $\bv\in\bbS^m$.
Then
\beq\label{ran-139}
\C(\ga_T)=\frac{\pi^2}{2}
-2\pi\int_{\bbS^m}\E_n(A_{\bv})\,d\sigma_m(\bv),
\eeq
where $\E_n$ is defined in \eqref{ran-302}.
\end{proposition}

\begin{proof}
To compute $\C(\ga_T)$, we apply \eqref{ran-296} with
$\by=T(\bx)$ and $\by'=T(\bx')$.
Since the absolute difference of two indicators is either zero or one,
Fubini's theorem gives
\[
\begin{aligned}
\C(\ga_T)
&=\iint_{\bbS^n\times\bbS^n}
d_n(\bx,\bx')d_m(T(\bx),T(\bx'))
\,d\sigma_n(\bx)\,d\sigma_n(\bx')\\
&=\pi\int_{\bbS^m}\left[
\iint_{\bbS^n\times\bbS^n}
d_n(\bx,\bx')
|1_{A_{\bv}}(\bx)-1_{A_{\bv}}(\bx')|
\,d\sigma_n(\bx)\,d\sigma_n(\bx')
\right]d\sigma_m(\bv).
\end{aligned}
\]
To evaluate the inner integral, we use
\[
|1_{A_{\bv}}(\bx)-1_{A_{\bv}}(\bx')|
=1_{A_{\bv}}(\bx)+1_{A_{\bv}}(\bx')
-2\,1_{A_{\bv}}(\bx)1_{A_{\bv}}(\bx').
\]
Antipodal symmetry gives, for every $\bx\in\bbS^n$,
\beq\label{ran-986}
\begin{aligned}
\int_{\bbS^n}d_n(\bx,\bx')\,d\sigma_n(\bx')
&=\frac12\int_{\bbS^n}
\bigl[d_n(\bx,\bx')+d_n(\bx,-\bx')\bigr]
\,d\sigma_n(\bx')=\frac\pi2.
\end{aligned}
\eeq
Combining these identities with the symmetry of $d_n$, we obtain
\[
\begin{aligned}
&\iint_{\bbS^n\times\bbS^n}
d_n(\bx,\bx')
|1_{A_{\bv}}(\bx)-1_{A_{\bv}}(\bx')|
\,d\sigma_n(\bx)\,d\sigma_n(\bx')\\
&\qquad=
2\int_{A_{\bv}}
\left[\int_{\bbS^n}d_n(\bx,\bx')\,d\sigma_n(\bx')\right]
\,d\sigma_n(\bx)-2\E_n(A_{\bv})\\
&\qquad\underset{\eqref{ran-986}}{=}
\pi\sigma_n(A_{\bv})-2\E_n(A_{\bv}).
\end{aligned}
\]
Now we compute the average of $\sigma_n(A_{\bv})$.
For each fixed $\bx\in\bbS^n$, the set
$\{\bv\in\bbS^m:T(\bx)\cdot\bv>0\}$ is a hemisphere.
Hence Fubini's theorem yields
\[
\begin{aligned}
\int_{\bbS^m}\sigma_n(A_{\bv})\,d\sigma_m(\bv)
&=\int_{\bbS^m}\int_{\bbS^n}
1_{\HH_{\bv}}(T(\bx))
\,d\sigma_n(\bx)\,d\sigma_m(\bv)\\
&=\int_{\bbS^n}\left[
\int_{\bbS^m}1_{\{T(\bx)\cdot\bv>0\}}
\,d\sigma_m(\bv)\right]d\sigma_n(\bx)=\int_{\bbS^n}\frac12\,d\sigma_n(\bx)=\frac12.
\end{aligned}
\]
Substituting these formulas into the expression for $\C(\ga_T)$ gives
\[
\begin{aligned}
\C(\ga_T)
&=\pi\int_{\bbS^m}
\bigl[\pi\sigma_n(A_{\bv})-2\E_n(A_{\bv})\bigr]
\,d\sigma_m(\bv)\\
&=\frac{\pi^2}{2}
-2\pi\int_{\bbS^m}\E_n(A_{\bv})\,d\sigma_m(\bv),
\end{aligned}
\]
which proves \eqref{ran-139}.
\end{proof}

\begin{proposition}
\label{prop:optimal-correlation}
Let $n\ge m\ge1$, and let $W\in\bbR^{(m+1)\times(n+1)}$
be such that $\Sigma=WW^{\mathsf T}$ is positive definite.
Every Borel map $T:(\bbS^n,\sigma_n)\to(\bbS^m,\nu_W)$ with
$T_\#\sigma_n=\nu_W$ satisfies
\beq\label{ran-174}
\C(\ga_T)\le\C(\ga_W)=M_n.
\eeq
\end{proposition}

\begin{proof}
First, we show that $\C(\ga_T)\le\C(\ga_W)$.
Lemma~\ref{ran-711} and $T_\#\sigma_n=\nu_W$ give
$\sigma_n(T^{-1}(\HH_{\bv}))=\nu_W(\HH_{\bv})=\frac12$,
while each $T_W^{-1}(\HH_{\bv})$ is a hemisphere up to null sets.
Using Proposition~\ref{prop:hemisphere-correlation} and 
\eqref{ran-438}, we obtain
for any hemisphere $\HH\subset\bbS^n$,
\beq\label{ran-615}
\C(\ga_T)\le\frac{\pi^2}{2}-2\pi\E_n(\HH)=\C(\ga_W).
\eeq

Now we show that $\C(\ga_W)=M_n$.
Applying \eqref{ran-139} to the identity map on $\bbS^n$,
whose correlation is $M_n$, gives
\beq\label{ran-714}
M_n=\frac{\pi^2}{2}-2\pi\E_n(\HH)=\C(\ga_W).
\eeq
This proves \eqref{ran-174}.
\end{proof}

\begin{proof}[Proof of the main theorem]
We prove global optimality and \eqref{ran-648} by showing that the
minimum squared distortion is
$\G_{2,1}(\ga_W)=M(\nu_W)-M_n$.
Theorem~\ref{thm:gw-gm} gives equality between the infimum over
couplings and the infimum over admissible maps:
\[
\inf_{\ga\in\Pi(\sigma_n,\nu_W)}\G_{2,1}(\ga)
=\inf_{T_\#\sigma_n=\nu_W}\G_{2,1}(\ga_T).
\]
It suffices to prove that every admissible map has squared distortion at least
$M(\nu_W)-M_n$ and that $T_W$ attains equality.
For every Borel map $T$ with $T_\#\sigma_n=\nu_W$, the distortion
expansion and Proposition~\ref{prop:optimal-correlation} give
\[
\begin{aligned}
\G_{2,1}(\ga_T)
&\underset{\eqref{ran-251}}{=}M_n+M(\nu_W)-2\C(\ga_T)\\
&\underset{\eqref{ran-174}}{\ge}M(\nu_W)-M_n
=\G_{2,1}(\ga_W)\ge0.
\end{aligned}
\]
The admissible map $T_W$ attains equality by \eqref{ran-174}.
Consequently, both infima equal
$\G_{2,1}(\ga_W)=M(\nu_W)-M_n$, so $\ga_W$ is globally
optimal. The definitions \eqref{ran-101} and \eqref{ran-585}
then yield \eqref{ran-648}.
\end{proof}

\appendix
\section{Appendix}\label{ran-407}

We give self-contained proofs of the hemisphere version of Stolarsky's
invariance principle \cite[Theorem~4.1]{BDM} and the spherical
rearrangement inequality used above. Throughout the appendix, the
geodesic distance is $d_m(\by,\by')=\arccos(\by\cdot\by')\in[0,\pi]$.

\begin{lemma}[\cite{BDM, BL17,Tab05}]
\label{ran-628}
Let $m\ge1$, and let $\mu$ be a Borel probability measure on
$\bbS^m$. For $\bv\in\bbS^m$, we set
$\HH_{\bv}=\{\by\in\bbS^m:\by\cdot\bv>0\}$.
The following identity holds:
\beq\label{ran-052}
\int_{\bbS^m}
\left(\mu(\HH_{\bv})-\frac12\right)^2\,d\sigma_m(\bv)
=\frac14-\frac1{2\pi}
\iint_{\bbS^m\times\bbS^m}
d_m(\by,\by')\,d\mu(\by)\,d\mu(\by').
\eeq
\end{lemma}

\begin{proof}
We first show that 
\beq\label{ran-296}
\int_{\bbS^m}
\lr|1_{\HH_{\bv}}(\by)-1_{\HH_{\bv}}(\by')\gr|^2
\,d\sigma_m(\bv)=\frac{d_m(\by,\by')}\pi.
\eeq
First, observe that the left-hand side of \eqref{ran-296} is the
probability that a uniformly chosen hemisphere separates $\by$ and
$\by'$:
\[
\int_{\bbS^m}
\lr|1_{\HH_{\bv}}(\by)-1_{\HH_{\bv}}(\by')\gr|^2
\,d\sigma_m(\bv)
=\mathbb P\bigl\{\bv\in\bbS^m:
\HH_{\bv}\text{ separates }\by\text{ and }\by'\bigr\}.
\]
For fixed $\by,\by'\in\bbS^m$, we write
$\theta=d_m(\by,\by')\in[0,\pi]$. 
\eqref{ran-296} reduces to
\[\mathbb P\bigl\{\bv\in\bbS^m:
\HH_{\bv}\text{ separates }\by\text{ and }\by'\bigr\}=\frac{\theta}{\pi}
\]

For $m=1$, which is the circle, one can easily see that the above is true. We now show that the above is true for any $m\ge 2$.
We consider two cases:~\\
\underline{Case 1: $\theta=0$ or $\theta=\pi$.}
For $\sigma_m$-almost every $\bv$, the indicator difference satisfies
\[
\lr|1_{\HH_{\bv}}(\by)-1_{\HH_{\bv}}(\by')\gr|^2
=\begin{cases}
0,&\theta=0\quad(\by'=\by),\\
1,&\theta=\pi\quad(\by'=-\by)
\end{cases}
.
\]
This proves \eqref{ran-296} at both endpoints.

\medskip
\noindent\underline{Case 2: $0<\theta<\pi$.}
After an orthogonal change of coordinates, we may assume that
\beq\label{ran-913}
\by=\mathbf e_1=(1,0,\ldots,0),
\qquad
\by'=(\cos\theta,\sin\theta,0,\ldots,0).
\eeq
For $\bv=(v_1,\ldots,v_{m+1})$, we have
\[
\by\cdot\bv=v_1,
\qquad
\by'\cdot\bv=v_1\cos\theta+v_2\sin\theta.
\]
Thus, outside the null equators already excluded, separation is
equivalent to
\beq\label{ran-915}
v_1(v_1\cos\theta+v_2\sin\theta)<0.
\eeq

The condition in \eqref{ran-915} depends only on the direction of
$(v_1,v_2)$. Define $\Phi:\bbS^m\to\bbS^1$ by
\[
\Phi(\bv)=\frac{(v_1,v_2)}{\sqrt{v_1^2+v_2^2}}
\qquad\text{when }(v_1,v_2)\ne(0,0),
\]
and set $\Phi(\bv)=(1,0)$ on the $\sigma_m$-null set
$\{\bv:v_1=v_2=0\}$. This defines a Borel map. We now prove that
\beq\label{ran-275}
\Phi_\#\sigma_m=\sigma_1.
\eeq
It suffices to show that $\Phi_\#\sigma_m$ is invariant under every
rotation of the circle.~\\
Let $Q_\alpha$ be rotation through an angle $\alpha$ in $\bbR^2$.
We apply this rotation to the first two coordinates of
$\bv\in\bbS^m$ by setting
\[
\widetilde Q_\alpha\bv
=\bigl(v_1\cos\alpha-v_2\sin\alpha,\,
       v_1\sin\alpha+v_2\cos\alpha,\,
       v_3,\ldots,v_{m+1}\bigr).
\]
Thus $\widetilde Q_\alpha$ rotates the first two coordinates and leaves
all the others unchanged. It is a rotation of $\bbR^{m+1}$,
so it maps $\bbS^m$ onto itself and preserves $\sigma_m$.
Since $Q_\alpha$ preserves Euclidean length, for $(v_1,v_2)\ne(0,0)$,
\[
\Phi(\widetilde Q_\alpha\bv)
=\frac{Q_\alpha(v_1,v_2)}{|Q_\alpha(v_1,v_2)|}
=Q_\alpha\left(\frac{(v_1,v_2)}{\sqrt{v_1^2+v_2^2}}\right)
=Q_\alpha\Phi(\bv).
\]
Now choose $\bv$ with distribution $\sigma_m$, and let
$D\subset\bbS^1$ be any Borel set. We compute
\[
\begin{aligned}
\mathbb P\bigl(Q_\alpha\Phi(\bv)\in D\bigr)
&=\int_{\bbS^m}1_D\bigl(Q_\alpha\Phi(\bv)\bigr)\,d\sigma_m(\bv)=\int_{\bbS^m}1_D\bigl(\Phi(\widetilde Q_\alpha\bv)\bigr)
\,d\sigma_m(\bv)\\
&=\int_{\bbS^m}1_D\bigl(\Phi(\bu)\bigr)\,d\sigma_m(\bu)=\mathbb P\bigl(\Phi(\bv)\in D\bigr).
\end{aligned}
\]
Since this holds for every Borel set
$D$, the random points $Q_\alpha\Phi(\bv)$ and $\Phi(\bv)$ have the same
distribution. Equivalently,
\[
(\Phi_\#\sigma_m)(Q_\alpha^{-1}D)=(\Phi_\#\sigma_m)(D),
\]
which is precisely rotation invariance of $\Phi_\#\sigma_m$.
This proves \eqref{ran-275}.
The indicator functions satisfy
\[
\lr|1_{\HH_{\bv}}(\by)-1_{\HH_{\bv}}(\by')\gr|^2
=\lr|1_{\HH_{\bv}}(\by)-1_{\HH_{\bv}}(\by')\gr|.
\]
Thus \eqref{ran-296} also holds with the absolute value in place
of its square.

To obtain \eqref{ran-052}, we integrate \eqref{ran-296} against
$\mu\otimes\mu$. Fubini's
theorem and \eqref{ran-296} give
\[
\begin{aligned}
&\iint_{\bbS^m\times\bbS^m}
d_m(\by,\by')\,d\mu(\by)\,d\mu(\by')\\
&\quad\underset{\eqref{ran-296}}{=}
\pi\int_{\bbS^m}\left[
\iint_{\bbS^m\times\bbS^m}
\lr|1_{\HH_{\bv}}(\by)-1_{\HH_{\bv}}(\by')\gr|^2
\,d\mu(\by)\,d\mu(\by')\right]d\sigma_m(\bv)\\
&\quad=\pi\int_{\bbS^m}
\lr[\mu(\HH_{\bv})+\mu(\HH_{\bv})-2\mu(\HH_{\bv})^2\gr]
\,d\sigma_m(\bv)=2\pi\int_{\bbS^m}
\left[\frac14-\left(\mu(\HH_{\bv})-\frac12\right)^2\right]
\,d\sigma_m(\bv)\\
&\quad=\frac\pi2-2\pi\int_{\bbS^m}
\left(\mu(\HH_{\bv})-\frac12\right)^2\,d\sigma_m(\bv),
\end{aligned}
\]
which is equivalent to \eqref{ran-052}.
\end{proof}

\begin{lemma}[Distances under the effect of reflection]\label{ran-261}
Let $n\ge1$ and $\bv\in\bbS^n$, and define
\[
\HH_{\bv}=\{\bx\in\bbS^n:\bx\cdot\bv>0\},
\qquad
R_{\bv}\bx=\bx-2(\bx\cdot\bv)\bv.
\]
For every $\bx,\by\in\HH_{\bv}$, the geodesic distances satisfy
\beq\label{ran-083}
d_n(\bx,\by)\le d_n(\bx,R_{\bv}\by).
\eeq
For every $\bx,\by\in\bbS^n$, reflection also gives the identities
\[
\begin{aligned}
d_n(R_{\bv}\bx,R_{\bv}\by)&=d_n(\bx,\by),\\
d_n(R_{\bv}\bx,\by)&=d_n(\bx,R_{\bv}\by).
\end{aligned}
\]
\end{lemma}

\begin{proof}
To prove \eqref{ran-083}, the monotonicity of $\arccos$ reduces the
claim to $\bx\cdot\by\ge\bx\cdot R_{\bv}\by$. By the definition
$R_{\bv}\by=\by-2(\by\cdot\bv)\bv$, we obtain
\beq\label{ran-362}
\begin{aligned}
\bx\cdot\by-\bx\cdot R_{\bv}\by
&=\bx\cdot(\by-R_{\bv}\by)=\bx\cdot\bigl(2(\by\cdot\bv)\bv\bigr)=2(\bx\cdot\bv)(\by\cdot\bv).
\end{aligned}
\eeq
Since $\bx,\by\in\HH_{\bv}$, the definition of this hemisphere
gives $\bx\cdot\bv>0$ and $\by\cdot\bv>0$. Their product is therefore
positive, which proves the required inequality.
The reflection $R_{\bv}$ is orthogonal and satisfies
$R_{\bv}^2=\id$, so it preserves geodesic distances and yields
\[
d_n(R_{\bv}\bx,\by)
=d_n(R_{\bv}\bx,R_{\bv}(R_{\bv}\by))
=d_n(\bx,R_{\bv}\by).
\]
This proves both distance identities.
\end{proof}
\medskip
\noindent\textbf{Polarization toward a hemisphere.}
Let $n\ge1$, let $A\subset\bbS^n$ be a Borel set, and let
$\bv\in\bbS^n$. We use the hemisphere $\HH_{\bv}$ and
reflection $R_{\bv}$ defined in Lemma~\ref{ran-261}.
The vector $\bv$ is normal to the reflecting hyperplane $\bv^\perp$
and points toward $\HH_{\bv}$. Thus choosing $\bv$ means
preferring the side of the hyperplane on which $\bv$ lies.
For each reflected pair $\{\bx,R_{\bv}\bx\}$ with
$\bx\in\HH_{\bv}$ and exactly one point in $A$, we place
that point on the preferred side
$\HH_{\bv}$. We leave every other pair unchanged, and we
also leave $A$ unchanged on the reflecting equator
$\bv^\perp\cap\bbS^n$. Applying this rule to all pairs gives the
\emph{polarization of $A$ toward $\HH_{\bv}$}, denoted by
$A^{\bv}$.
Thus a point on the preferred side is included whenever it or its
reflection belongs to $A$. A point on the opposite side is included
only when it and its reflection both belong to $A$.

Equivalently, the indicator functions satisfy
\beq\label{ran-516}
\begin{aligned}
1_{A^{\bv}}(\bx)&=\max\{1_A(\bx),1_A(R_{\bv}\bx)\},\\
1_{A^{\bv}}(R_{\bv}\bx)&=\min\{1_A(\bx),1_A(R_{\bv}\bx)\},
\end{aligned}
\qquad (\bx\in\HH_{\bv}).
\eeq

\begin{lemma}[Polarization preserves measure]\label{ran-742}
Let $n\ge1$, let $A\subset\bbS^n$ be a Borel set, and let
$\bv\in\bbS^n$. Then the polarization $A^{\bv}$ satisfies
\beq\label{ran-206}
\sigma_n(A^{\bv})=\sigma_n(A).
\eeq
\end{lemma}

\begin{proof}
To compute $\sigma_n(A^{\bv})$, we split the sphere into its two
hemispheres and the reflecting equator. Since the equator
$\bv^\perp\cap\bbS^n$ has $\sigma_n$-measure zero, we have
\[
\sigma_n(A^{\bv})
=\int_{\HH_{\bv}}1_{A^{\bv}}(\bx)\,d\sigma_n(\bx)
+\int_{\HH_{-\bv}}1_{A^{\bv}}(\by)\,d\sigma_n(\by).
\]
In the second integral, we make the change of variables
$\by=R_{\bv}\bx$. The reflection $R_{\bv}$ maps
$\HH_{\bv}$ bijectively onto $\HH_{-\bv}$ and
preserves surface measure, so this substitution gives
\[
\int_{\HH_{-\bv}}1_{A^{\bv}}(\by)\,d\sigma_n(\by)
=\int_{\HH_{\bv}}1_{A^{\bv}}(R_{\bv}\bx)\,d\sigma_n(\bx).
\]
The elementary identity $\max\{a,b\}+\min\{a,b\}=a+b$, applied to
$a=1_A(\bx)$ and $b=1_A(R_{\bv}\bx)$ in \eqref{ran-516}, yields
\[
1_{A^{\bv}}(\bx)+1_{A^{\bv}}(R_{\bv}\bx)
=1_A(\bx)+1_A(R_{\bv}\bx)
\qquad (\bx\in\HH_{\bv}).
\]
Combining these identities and reversing the same change of variables
for $1_A$, we obtain
\[
\begin{aligned}
\sigma_n(A^{\bv})
&=\int_{\HH_{\bv}}
\bigl[1_{A^{\bv}}(\bx)+1_{A^{\bv}}(R_{\bv}\bx)\bigr]
\,d\sigma_n(\bx)=\int_{\HH_{\bv}}
\bigl[1_A(\bx)+1_A(R_{\bv}\bx)\bigr]\,d\sigma_n(\bx)\\
&=\int_{\HH_{\bv}}1_A(\bx)\,d\sigma_n(\bx)
+\int_{\HH_{-\bv}}1_A(\by)\,d\sigma_n(\by)=\sigma_n(A).
\end{aligned}
\]
This proves \eqref{ran-206}.
\end{proof}

We next show that polarization does not increase distance energy.

\begin{lemma}\label{ran-487}
Let $n\ge1$, let $A\subset\bbS^n$ be a Borel set, and let
$\bv\in\bbS^n$. Then $\E_n(A^{\bv})\le\E_n(A)$.
\end{lemma}

\begin{proof}
To compute $\E_n(A)-\E_n(A^{\bv})$, let $B\in\{A,A^{\bv}\}$.
Reflection maps $\HH_{\bv}$ onto $\HH_{-\bv}$ and
preserves $\sigma_n$. Since the reflecting equator has measure zero,
every integrable function $F$ satisfies
\beq\label{ran-317}
\int_{\bbS^n}F\,d\sigma_n
=\int_{\HH_{\bv}}F(\bx)\,d\sigma_n(\bx)
+\int_{\HH_{\bv}}F(R_{\bv}\bx)\,d\sigma_n(\bx).
\eeq
The energy satisfies
\[
\begin{aligned}
\E_n(B)
&=\int_{\bbS^n}\int_{\bbS^n}
 d_n(\bx,\by)1_B(\bx)1_B(\by)
 \,d\sigma_n(\by)\,d\sigma_n(\bx)\\[1ex]
&\underset{\substack{\eqref{ran-317}\\\text{in }\bx}}{=}
 \int_{\HH_{\bv}}\int_{\bbS^n}
 d_n(\bx,\by)1_B(\bx)1_B(\by)
 \,d\sigma_n(\by)\,d\sigma_n(\bx)\\
&\quad+\int_{\HH_{\bv}}\int_{\bbS^n}
 d_n(R_{\bv}\bx,\by)1_B(R_{\bv}\bx)1_B(\by)
 \,d\sigma_n(\by)\,d\sigma_n(\bx)\\[1ex]
&\underset{\substack{\eqref{ran-317}\\\text{in }\by}}{=}
 \iint_{\HH_{\bv}\times\HH_{\bv}}
 d_n(\bx,\by)1_B(\bx)1_B(\by)
 \,d\sigma_n(\by)\,d\sigma_n(\bx)\\
&\quad+\iint_{\HH_{\bv}\times\HH_{\bv}}
 d_n(\bx,R_{\bv}\by)1_B(\bx)1_B(R_{\bv}\by)
 \,d\sigma_n(\by)\,d\sigma_n(\bx)\\
&\quad+\iint_{\HH_{\bv}\times\HH_{\bv}}
 d_n(R_{\bv}\bx,\by)1_B(R_{\bv}\bx)1_B(\by)
 \,d\sigma_n(\by)\,d\sigma_n(\bx)\\
&\quad+\iint_{\HH_{\bv}\times\HH_{\bv}}
 d_n(R_{\bv}\bx,R_{\bv}\by)1_B(R_{\bv}\bx)1_B(R_{\bv}\by)
 \,d\sigma_n(\by)\,d\sigma_n(\bx).
\end{aligned}
\]
Each product of indicators equals one exactly when both points
belong to $B$.
The distance identities in Lemma~\ref{ran-261} are
\[
d_n(R_{\bv}\bx,R_{\bv}\by)=d_n(\bx,\by),
\qquad
d_n(R_{\bv}\bx,\by)=d_n(\bx,R_{\bv}\by).
\]
Substituting these identities into the four terms yields
\[
\begin{aligned}
\E_n(B)
&=\iint_{\HH_{\bv}\times\HH_{\bv}}\Bigl\{
 d_n(\bx,\by)
 \bigl[1_B(\bx)1_B(\by)+1_B(R_{\bv}\bx)1_B(R_{\bv}\by)\bigr]\\
&\qquad+d_n(\bx,R_{\bv}\by)
 \bigl[1_B(\bx)1_B(R_{\bv}\by)+1_B(R_{\bv}\bx)1_B(\by)\bigr]
 \Bigr\}\,d\sigma_n(\by)\,d\sigma_n(\bx).
\end{aligned}
\]
Using
$d_n(\bx,R_{\bv}\by)=d_n(\bx,\by)
+[d_n(\bx,R_{\bv}\by)-d_n(\bx,\by)]$
and factoring the coefficient of $d_n(\bx,\by)$, we obtain
\[
\begin{aligned}
&\E_n(B)
=\iint_{\HH_{\bv}\times\HH_{\bv}}\Bigl\{
 d_n(\bx,\by)
 \bigl[1_B(\bx)+1_B(R_{\bv}\bx)\bigr]
 \bigl[1_B(\by)+1_B(R_{\bv}\by)\bigr]\\
&\qquad+\bigl[d_n(\bx,R_{\bv}\by)-d_n(\bx,\by)\bigr]
 \bigl[1_B(\bx)1_B(R_{\bv}\by)+1_B(R_{\bv}\bx)1_B(\by)\bigr]
 \Bigr\}d\sigma_n(\by)\,d\sigma_n(\bx).
\end{aligned}
\]
Substituting $B=A$ and $B=A^{\bv}$ into the above, we get\[
\begin{aligned}
&\E_n(A)-\E_n(A^{\bv})\\
&=\iint_{\HH_{\bv}\times\HH_{\bv}}
d_n(\bx,\by)\Bigl\{
\bigl[1_A(\bx)+1_A(R_{\bv}\bx)\bigr]
\bigl[1_A(\by)+1_A(R_{\bv}\by)\bigr]\\
&\qquad\qquad-
\bigl[1_{A^{\bv}}(\bx)+1_{A^{\bv}}(R_{\bv}\bx)\bigr]
\bigl[1_{A^{\bv}}(\by)+1_{A^{\bv}}(R_{\bv}\by)\bigr]
\Bigr\}\,d\sigma_n(\by)\,d\sigma_n(\bx)\\
&\quad+\iint_{\HH_{\bv}\times\HH_{\bv}}
\bigl[d_n(\bx,R_{\bv}\by)-d_n(\bx,\by)\bigr]\\
&\qquad\quad\times\Bigl\{
1_A(\bx)1_A(R_{\bv}\by)+1_A(R_{\bv}\bx)1_A(\by)\\
&\qquad\qquad
-1_{A^{\bv}}(\bx)1_{A^{\bv}}(R_{\bv}\by)
-1_{A^{\bv}}(R_{\bv}\bx)1_{A^{\bv}}(\by)
\Bigr\}\,d\sigma_n(\by)\,d\sigma_n(\bx)\\
&=:(\mathrm I)+(\mathrm{II}),
\end{aligned}
\]
where $(\mathrm I)$ and $(\mathrm{II})$ denote the first and second
integrals, respectively. We prove that $(\mathrm I)=0$ and
$(\mathrm{II})\ge0$.

\medskip
\noindent\emph{The term $(\mathrm I)$ vanishes.}
For every $\bx\in\HH_{\bv}$, the max--min identities
\eqref{ran-516} give
\[
\begin{aligned}
1_{A^{\bv}}(\bx)+1_{A^{\bv}}(R_{\bv}\bx)
&=\max\{1_A(\bx),1_A(R_{\bv}\bx)\}+\min\{1_A(\bx),1_A(R_{\bv}\bx)\}\\
&=1_A(\bx)+1_A(R_{\bv}\bx).
\end{aligned}
\]
The same equality holds at $\by$, so the two products in
$(\mathrm I)$ agree:
\[
\begin{aligned}
&\bigl[1_{A^{\bv}}(\bx)+1_{A^{\bv}}(R_{\bv}\bx)\bigr]
\bigl[1_{A^{\bv}}(\by)+1_{A^{\bv}}(R_{\bv}\by)\bigr]\\
&\qquad=
\bigl[1_A(\bx)+1_A(R_{\bv}\bx)\bigr]
\bigl[1_A(\by)+1_A(R_{\bv}\by)\bigr].
\end{aligned}
\]
Consequently,
\[
(\mathrm I)
=\iint_{\HH_{\bv}\times\HH_{\bv}}
d_n(\bx,\by)\cdot0\,d\sigma_n(\by)\,d\sigma_n(\bx)=0.
\]

\medskip
\noindent\emph{The term $(\mathrm{II})$ is nonnegative.}
For $a,b\in\{0,1\}$, we have $\min\{a,b\}=ab$ and
$\max\{a,b\}=a+b-ab$. Hence \eqref{ran-516} gives, for
$\bx\in\HH_{\bv}$,
\[
\begin{aligned}
1_{A^{\bv}}(\bx)
&=1_A(\bx)+1_A(R_{\bv}\bx)-1_A(\bx)1_A(R_{\bv}\bx),\\
1_{A^{\bv}}(R_{\bv}\bx)
&=1_A(\bx)1_A(R_{\bv}\bx).
\end{aligned}
\]
Substituting these expressions at $\bx$ and $\by$ into
$(\mathrm{II})$, we obtain
\[
\begin{aligned}
(\mathrm{II})
&=\iint_{\HH_{\bv}\times\HH_{\bv}}
\bigl[d_n(\bx,R_{\bv}\by)-d_n(\bx,\by)\bigr]\\
&\quad\times\Bigl\{
1_A(\bx)1_A(R_{\bv}\by)+1_A(R_{\bv}\bx)1_A(\by)\\
&\qquad-
\bigl[1_A(\bx)+1_A(R_{\bv}\bx)-1_A(\bx)1_A(R_{\bv}\bx)\bigr]
1_A(\by)1_A(R_{\bv}\by)\\
&\qquad-1_A(\bx)1_A(R_{\bv}\bx)
\bigl[1_A(\by)+1_A(R_{\bv}\by)-1_A(\by)1_A(R_{\bv}\by)\bigr]
\Bigr\} d\sigma_n(\by)\,d\sigma_n(\bx).
\end{aligned}
\]
Expanding and factoring the expression in braces yields
\[
\begin{aligned}
(\mathrm{II})
&=\iint_{\HH_{\bv}\times\HH_{\bv}}
\bigl[d_n(\bx,R_{\bv}\by)-d_n(\bx,\by)\bigr]\\
&\quad\times\Bigl\{
1_A(\bx)\bigl(1-1_A(R_{\bv}\bx)\bigr)
\bigl(1-1_A(\by)\bigr)1_A(R_{\bv}\by)\\
&\qquad+
\bigl(1-1_A(\bx)\bigr)1_A(R_{\bv}\bx)
1_A(\by)\bigl(1-1_A(R_{\bv}\by)\bigr)
\Bigr\}d\sigma_n(\by)\,d\sigma_n(\bx)
\underset{\eqref{ran-083}}{\ge}0.
\end{aligned}
\]
It follows that
$\E_n(A)-\E_n(A^{\bv})=(\mathrm I)+(\mathrm{II})=(\mathrm{II})\ge0$.

\end{proof}

\begin{definition}\label{ran-428}
Let $n\ge1$, fix $\mathbf h\in\bbS^n$, and let
$\HH=\{\bx\in\bbS^n:\bx\cdot\mathbf h>0\}$.
For this fixed hemisphere and every Borel set $B\subset\bbS^n$,
we define
\[
\delta(B)=\sigma_n(B\setminus\HH).
\]
If $\sigma_n(B)=\frac12$, then
\[
\delta(B)=\frac12-\sigma_n(B\cap\HH)
=\sigma_n(\HH\setminus B).
\]
\end{definition}

\begin{lemma}\label{ran-594}
Let $\HH$, $\mathbf h$, and $\delta$ be as in
Definition~\ref{ran-428}.
Let $A\subset\bbS^n$ be a Borel set. For every $\bv\in\bbS^n$,
we have
\beq\label{ran-621}
\begin{aligned}
\delta(A)-\delta(A^{\bv})
&=\int_{\HH_{\bv}}
1_{\HH\setminus A}(\bx)
1_{A\setminus\HH}(R_{\bv}\bx)\,d\sigma_n(\bx)-\int_{\HH_{\bv}}
1_{\HH^c\setminus A}(\bx)
1_{A\cap\HH}(R_{\bv}\bx)\,d\sigma_n(\bx).
\end{aligned}
\eeq
The first integral measures the mass transferred by polarization
from $\HH^c$ into $\HH$, whereas the second measures the mass
transferred from $\HH$ into $\HH^c$.
\end{lemma}

\begin{proof}
We first fix an arbitrary direction $\bv\in\bbS^n$. Using $\sigma_n(A^{\bv})=\sigma_n(A)$ and \eqref{ran-317}, we get
\beq\label{ran-234}
\begin{aligned}
\delta(A)-\delta(A^{\bv})
&=\bigl[\sigma_n(A)-\sigma_n(A\cap\HH)\bigr]-\bigl[\sigma_n(A^{\bv})-\sigma_n(A^{\bv}\cap\HH)\bigr]\\
&=\sigma_n(A^{\bv}\cap\HH)-\sigma_n(A\cap\HH)\\
&=\int_{\bbS^n}1_{\HH}(\bx)
\bigl[1_{A^{\bv}}(\bx)-1_A(\bx)\bigr]\,d\sigma_n(\bx)\\
&=\int_{\HH_{\bv}}1_{\HH}(\bx)
\bigl[1_{A^{\bv}}(\bx)-1_A(\bx)\bigr]\,d\sigma_n(\bx)\\
&\quad+\int_{\HH_{\bv}}1_{\HH}(R_{\bv}\bx)
\bigl[1_{A^{\bv}}(R_{\bv}\bx)-1_A(R_{\bv}\bx)\bigr]
\,d\sigma_n(\bx).
\end{aligned}
\eeq
For $\bx\in\HH_{\bv}$, using \eqref{ran-516}, we get  
\[
\begin{cases}
1_{A^{\bv}}(\bx)-1_A(\bx)
&=\bigl(1-1_A(\bx)\bigr)1_A(R_{\bv}\bx),\\
1_{A^{\bv}}(R_{\bv}\bx)-1_A(R_{\bv}\bx)
&=-\bigl(1-1_A(\bx)\bigr)1_A(R_{\bv}\bx).
\end{cases}
\]
Substituting the above into \eqref{ran-234} yields
\[
\begin{aligned}
\delta(A)-\delta(A^{\bv})
&=\int_{\HH_{\bv}}1_{\HH}(\bx)
\bigl(1-1_A(\bx)\bigr)1_A(R_{\bv}\bx)\,d\sigma_n(\bx)\\
&\quad-\int_{\HH_{\bv}}1_{\HH}(R_{\bv}\bx)
\bigl(1-1_A(\bx)\bigr)1_A(R_{\bv}\bx)\,d\sigma_n(\bx)\\
&=\int_{\HH_{\bv}}\bigl(1-1_A(\bx)\bigr)1_A(R_{\bv}\bx)
\bigl[1_{\HH}(\bx)-1_{\HH}(R_{\bv}\bx)\bigr]
\,d\sigma_n(\bx).
\end{aligned}
\]
Using the identity $a(1-b)-(1-a)b=a-b$  with $a=1_{\HH}(\bx)$ and
$b=1_{\HH}(R_{\bv}\bx)$, we have
\[
\begin{aligned}
1_{\HH}(\bx)-1_{\HH}(R_{\bv}\bx)
&=1_{\HH}(\bx)1_{\HH^c}(R_{\bv}\bx)
-1_{\HH^c}(\bx)1_{\HH}(R_{\bv}\bx).
\end{aligned}
\]
Substituting this expression into the preceding formula yields
\eqref{ran-621}.\end{proof}

\begin{corollary}\label{ran-853}
Let $\HH$, $\mathbf h$, and $\delta$ be as in
Definition~\ref{ran-428}.
Let $A\subset\bbS^n$ be a Borel set, and let $\bv\in\bbS^n$
satisfy $\bv\cdot\mathbf h>0$. Then
\beq\label{ran-241}
\delta(A)-\delta(A^{\bv})
=\int_{\HH\setminus A}
1_{\HH_{\bv}}(\bx)1_{A\setminus\HH}(R_{\bv}\bx)
\,d\sigma_n(\bx)\ge0.
\eeq
\end{corollary}

\begin{proof}
Using \eqref{ran-621}, it suffices to show that
\[
\begin{aligned}
&\int_{\HH_{\bv}}
1_{\HH^c\setminus A}(\bx)
1_{A\cap\HH}(R_{\bv}\bx)\,d\sigma_n(\bx)=\int_{\bbS^n}1_{\HH_{\bv}}(\bx)
1_{\HH^c\setminus A}(\bx)
1_{A\cap\HH}(R_{\bv}\bx)\,d\sigma_n(\bx)=0.
\end{aligned}
\]
Suppose that all three indicator functions equal $1$ at some $\bx$.
Then $\bx\in\HH_{\bv}\cap\HH^c$ and $R_{\bv}\bx\in\HH$.
Since $\mathbf h\cdot\bv>0$, applying \eqref{ran-362} to the pair
$(\mathbf h,\bx)$ yields
\[
\bx\cdot\mathbf h
=(R_{\bv}\bx)\cdot\mathbf h
+2(\bx\cdot\bv)(\mathbf h\cdot\bv)>0,
\]
contradicting $\bx\in\HH^c$. Thus the integrand vanishes identically.
Removing the zero integral and rewriting the remaining integral
over $\HH\setminus A$, we obtain \eqref{ran-241}\end{proof}

\begin{lemma}[\cite{Burchard11}]\label{ran-906}
Let $n\ge1$, and let $\HH$, $\mathbf h$, and $\delta$ be as in
Definition~\ref{ran-428}.
Let $A\subset\bbS^n$ be a Borel set with $\sigma_n(A)=\frac12$.
If $\delta(A)>0$, or equivalently $\sigma_n(\HH\setminus A)>0$,
then there exists $\bv\in\HH$ such that
\beq\label{ran-804}
\delta(A^{\bv})\le\delta(A)-2^{-n}\delta(A)^2.
\eeq
\end{lemma}

\begin{proof}
Following the averaging argument of Burchard~\cite{Burchard11},
we average \eqref{ran-241} over $\bv\in\HH$ to prove \eqref{ran-804}.
To this end, we show that
\[
\int_{\HH}\bigl[\delta(A)-\delta(A^{\bv})\bigr]\,d\sigma_n(\bv)
\ge 2^{-n}\delta(A)^2.
\]
First, using Corollary~\ref{ran-853}, we obtain
\beq\label{ran-583}
\begin{aligned}
&\int_{\HH}\bigl[\delta(A)-\delta(A^{\bv})\bigr]\,d\sigma_n(\bv)=\int_{\HH}\int_{\HH\setminus A}
1_{\HH_{\bv}}(\bx)1_{A\setminus\HH}(R_{\bv}\bx)
\,d\sigma_n(\bx)\,d\sigma_n(\bv)\\
&\quad=\int_{\HH\setminus A}\int_{\HH}
1_{\HH_{\bv}}(\bx)1_{A\setminus\HH}(R_{\bv}\bx)
\,d\sigma_n(\bv)\,d\sigma_n(\bx).
\end{aligned}
\eeq

For fixed $\bx\in\HH\setminus A$, we first evaluate the inner
integral. By the definition of $\HH_{\bv}$, we have
\[
\begin{aligned}
&\int_{\HH}1_{\HH_{\bv}}(\bx)
1_{A\setminus\HH}(R_{\bv}\bx)\,d\sigma_n(\bv)=\int_{\{\bv\in\HH:\,\bx\cdot\bv>0\}}
1_{A\setminus\HH}(R_{\bv}\bx)\,d\sigma_n(\bv)\\
&\quad=\int_{\{\bv\in\bbS^n:\,\bx\cdot\bv>0\}}
1_{\HH}(\bv)1_{A\setminus\HH}(R_{\bv}\bx)\,d\sigma_n(\bv).
\end{aligned}
\]
Keeping $\bx\in\HH\setminus A$ fixed, we now set
\[
\by=R_{\bv}\bx.
\]
On the hemisphere $\{\bv\in\bbS^n:\bx\cdot\bv>0\}$, this map
is a bijection onto $\bbS^n\setminus\{\bx\}$, with inverse and
surface element
\beq\label{ran-690}
\bv=\frac{\bx-\by}{|\bx-\by|},
\qquad
d\sigma_n(\bv)=\frac{d\sigma_n(\by)}{2|\bx-\by|^{n-1}},
\eeq
where $|\bx-\by|$ is Euclidean distance.
Now using \eqref{ran-690}, we obtain
\[
\begin{aligned}
&\int_{\{\bv\in\bbS^n:\,\bx\cdot\bv>0\}}
1_{\HH}(\bv)1_{A\setminus\HH}(R_{\bv}\bx)\,d\sigma_n(\bv)\\
&\quad=\int_{\bbS^n\setminus\{\bx\}}
1_{\HH}\left(\frac{\bx-\by}{|\bx-\by|}\right)
1_{A\setminus\HH}(\by)
\frac{d\sigma_n(\by)}{2|\bx-\by|^{n-1}}\\
&\quad=\int_{A\setminus\HH}
1_{\HH}\left(\frac{\bx-\by}{|\bx-\by|}\right)
\frac{d\sigma_n(\by)}{2|\bx-\by|^{n-1}}.
\end{aligned}
\]
The last equality uses $\bx\notin A$, so that
$A\setminus\HH\subset\bbS^n\setminus\{\bx\}$. We will now show that
\[\frac{\bx-\by}{|\bx-\by|}\in \HH
\]
Indeed, $\bx\in\HH$ and $\by\notin\HH$ imply
\[
\left(\frac{\bx-\by}{|\bx-\by|}\right)\cdot\mathbf h
=\frac{\bx\cdot\mathbf h-\by\cdot\mathbf h}{|\bx-\by|}>0.
\]
Consequently, the inner integral in \eqref{ran-583} satisfies
\[
\begin{aligned}
&\int_{\HH}1_{\HH_{\bv}}(\bx)
1_{A\setminus\HH}(R_{\bv}\bx)\,d\sigma_n(\bv)=\int_{A\setminus\HH}
\frac{d\sigma_n(\by)}{2|\bx-\by|^{n-1}}\\
&\quad\underset{|\bx-\by|\le2}{\ge}
2^{-n}\sigma_n(A\setminus\HH)=2^{-n}\delta(A).
\end{aligned}
\]
Integrating the above over $\bx\in\HH\setminus A$ and
using \eqref{ran-241}, we get
\beq\label{ran-325}
\begin{aligned}
&\int_{\HH}\bigl[\delta(A)-\delta(A^{\bv})\bigr]\,d\sigma_n(\bv)\\
&\quad=\int_{\HH\setminus A}\int_{\HH}
1_{\HH_{\bv}}(\bx)1_{A\setminus\HH}(R_{\bv}\bx)
\,d\sigma_n(\bv)\,d\sigma_n(\bx)\\
&\quad\ge2^{-n}\delta(A)\sigma_n(\HH\setminus A)
=2^{-n}\delta(A)^2.
\end{aligned}
\eeq
Since $\sigma_n(\HH)=\frac12$ and $\delta(A)>0$, we obtain
\[
\begin{aligned}
\sup_{\bv\in\HH}\bigl[\delta(A)-\delta(A^{\bv})\bigr]
&\ge 2\int_{\HH}\bigl[\delta(A)-\delta(A^{\bv})\bigr]
\,d\sigma_n(\bv)\\
&\underset{\eqref{ran-325}}{\ge}
2^{1-n}\delta(A)^2>2^{-n}\delta(A)^2.
\end{aligned}
\]
Hence, there exists $\bv\in\HH$ such that
$\delta(A)-\delta(A^{\bv})>2^{-n}\delta(A)^2$,
which implies \eqref{ran-804}.

\end{proof}

We now prove a special case of spherical rearrangement
\cite{Riesz30,BS}. The proof uses successive polarizations to decrease
the distance energy while making the sets converge in measure to a
hemisphere.

\begin{lemma}[Spherical rearrangement]
\label{ran-672}
Let $n\ge1$, let $A\subset\bbS^n$ be a Borel set with
$\sigma_n(A)=\frac12$, and let $\HH\subset\bbS^n$ be a hemisphere.
Their distance energies satisfy
\beq\label{ran-438}
\E_n(A)\ge\E_n(\HH),
\qquad
\E_n(A)=\iint_{A\times A}d_n(\bx,\by)
\,d\sigma_n(\bx)\,d\sigma_n(\by).
\eeq
More generally, every bounded nonnegative nonincreasing function
$\mathcal{K}:[0,\pi]\to[0,\infty)$ satisfies
\beq\label{ran-927}
\iint_{A\times A}\mathcal{K}(d_n(\bx,\by))
\,d\sigma_n(\bx)\,d\sigma_n(\by)
\le
\iint_{\HH\times \HH}\mathcal{K}(d_n(\bx,\by))
\,d\sigma_n(\bx)\,d\sigma_n(\by).
\eeq
\end{lemma}

\begin{proof}
To prove \eqref{ran-438}, it suffices to construct successive
polarizations $A_j$ of $A$ such that
\[
A_0=A,\qquad
\sigma_n(A_j)=\frac12,\qquad
\E_n(A_{j+1})\le\E_n(A_j),\qquad
\|1_{A_j}-1_{\HH}\|_{L^1(\sigma_n)}\longrightarrow0.
\]
Indeed, the bound $d_n\le\pi$ will then give
$\E_n(\HH)=\lim_j\E_n(A_j)\le\E_n(A)$, as verified below.
The measure constraint and energy inequality hold at each
polarization step by Lemmas~\ref{ran-742} and~\ref{ran-487}. We therefore need to choose
the directions so that the sets converge to $\HH$.

Let $\mathbf h$ and $\delta$ be as in Definition~\ref{ran-428}
for this fixed hemisphere.
Starting from $A_0=A$, we choose $\bv_j\in\HH$ by Lemma~\ref{ran-906}
whenever $\delta(A_j)>0$ and set $A_{j+1}=A_j^{\bv_j}$.
If $\delta(A_j)=0$, we keep the sequence constant thereafter.
Lemmas~\ref{ran-742} and~\ref{ran-487} give
\[
\sigma_n(A_j)=\frac12,\qquad
\E_n(A_{j+1})\le\E_n(A_j)\le\E_n(A),
\]
and \eqref{ran-804} gives
\[
0\le\delta(A_{j+1})
\le\delta(A_j)-2^{-n}\delta(A_j)^2
\le\delta(A_j).
\]
The sequence $\delta(A_j)$ is nonnegative and decreasing, so it
converges. Therefore,
\[
0\le2^{-n}\delta(A_j)^2
\le\delta(A_j)-\delta(A_{j+1})\longrightarrow0.
\]
Using Definition~\ref{ran-428} and $\sigma_n(A_j)=\frac12$,
we obtain
\beq\label{ran-157}
\begin{aligned}
\|1_{A_j}-1_{\HH}\|_{L^1(\sigma_n)}
&=\sigma_n(A_j\mathbin\triangle\HH)\\
&=\sigma_n(A_j\setminus\HH)+\sigma_n(\HH\setminus A_j)
=2\delta(A_j)\longrightarrow0.
\end{aligned}
\eeq
To pass to the limit in the energy, we use
\[
\begin{aligned}
&\bigl|1_{A_j}(\bx)1_{A_j}(\by)-1_{\HH}(\bx)1_{\HH}(\by)\bigr|\\
&\quad=
\bigl|\bigl[1_{A_j}(\bx)-1_{\HH}(\bx)\bigr]1_{A_j}(\by)
+1_{\HH}(\bx)\bigl[1_{A_j}(\by)-1_{\HH}(\by)\bigr]\bigr|\\
&\quad\le
|1_{A_j}(\bx)-1_{\HH}(\bx)|
+|1_{A_j}(\by)-1_{\HH}(\by)|.
\end{aligned}
\]
Since $d_n\le\pi$ and $\sigma_n(\bbS^n)=1$, it follows that
\[
|\E_n(A_j)-\E_n(\HH)|
\le2\pi\|1_{A_j}-1_{\HH}\|_{L^1(\sigma_n)}
\underset{\eqref{ran-157}}{\longrightarrow}0.
\]
Combining this limit with Lemma~\ref{ran-487} proves \eqref{ran-438}:
\[
\E_n(\HH)=\lim_{j\to\infty}\E_n(A_j)\le\E_n(A).
\]
We now prove \eqref{ran-927} using the same sequence $A_j$.
We first show that a single polarization cannot decrease the integral
with kernel $\mathcal{K}$. Using a similar argument as in 
Lemma~\ref{ran-487}, we get, for $x\in\HH_{\bv}$:
\[
\begin{aligned}
&\iint_{B\times B}\mathcal{K}(d_n(\bx,\by))
\,d\sigma_n(\bx)\,d\sigma_n(\by)
-\iint_{B^{\bv}\times B^{\bv}}\mathcal{K}(d_n(\bx,\by))
\,d\sigma_n(\bx)\,d\sigma_n(\by)\\
&\quad=\iint_{\HH_{\bv}\times\HH_{\bv}}
\bigl[\mathcal{K}(d_n(\bx,R_{\bv}\by))
-\mathcal{K}(d_n(\bx,\by))\bigr]\\
&\qquad\times\Bigl\{
1_B(\bx)\bigl(1-1_B(R_{\bv}\bx)\bigr)
\bigl(1-1_B(\by)\bigr)1_B(R_{\bv}\by)\\
&\qquad\quad+
\bigl(1-1_B(\bx)\bigr)1_B(R_{\bv}\bx)
1_B(\by)\bigl(1-1_B(R_{\bv}\by)\bigr)
\Bigr\}\,d\sigma_n(\bx)\,d\sigma_n(\by).
\end{aligned}
\]
On the other hand,
\eqref{ran-083} and the fact that $\mathcal{K}$ is nonincreasing give
\[
\mathcal{K}(d_n(\bx,R_{\bv}\by))
-\mathcal{K}(d_n(\bx,\by))\le0
\qquad (\bx,\by\in\HH_{\bv}).
\]
This implies
\[
\iint_{B\times B}\mathcal{K}(d_n(\bx,\by))\,d\sigma_n(\bx)\,d\sigma_n(\by)
\le
\iint_{B^{\bv}\times B^{\bv}}\mathcal{K}(d_n(\bx,\by))
\,d\sigma_n(\bx)\,d\sigma_n(\by).
\]
Applying this inequality with $B=A_j$ and $\bv=\bv_j$ shows that
the kernel integrals are nondecreasing along the sequence, with
equality at every step where the sequence is constant. Since $A_0=A$,
we obtain
\[
\iint_{A\times A}\mathcal{K}(d_n(\bx,\by))\,d\sigma_n(\bx)\,d\sigma_n(\by)
\le
\iint_{A_j\times A_j}\mathcal{K}(d_n(\bx,\by))
\,d\sigma_n(\bx)\,d\sigma_n(\by).
\]
To pass to the limit, we apply the estimate
\[
\begin{aligned}
&\left|
\iint_{A_j\times A_j}\mathcal{K}(d_n(\bx,\by))
\,d\sigma_n(\bx)\,d\sigma_n(\by)
-\iint_{\HH\times\HH}\mathcal{K}(d_n(\bx,\by))
\,d\sigma_n(\bx)\,d\sigma_n(\by)
\right|\\
&\quad\le2\|\mathcal{K}\|_\infty
\|1_{A_j}-1_{\HH}\|_{L^1(\sigma_n)}
\underset{\eqref{ran-157}}{\longrightarrow}0.
\end{aligned}
\]
Letting $j\to\infty$ in the inequality comparing the integrals over
$A\times A$ and $A_j\times A_j$ proves \eqref{ran-927}.
For $\mathcal{K}(t)=\pi-t$, the identity
\[
\iint_{B\times B}(\pi-d_n(\bx,\by))
\,d\sigma_n(\bx)\,d\sigma_n(\by)
=\pi\sigma_n(B)^2-\E_n(B)
\]
shows that \eqref{ran-927} reduces to
$\pi/4-\E_n(A)\le\pi/4-\E_n(\HH)$, as used in the main proof.
\end{proof}

\paragraph*{Acknowledgement.}
The author is supported by the NSFC Excellent Young Scientists Fund (Overseas) and the Research Start-up Fund of Shanghai Jiao Tong University. Part of this work was carried out during the author's research visits to the Institute of Applied Mathematics (IAM) at the University of Economics Ho Chi Minh City (UEH), the Institute for Mathematical Sciences (IMS) at the National University of Singapore (NUS), and the National Center for Theoretical Sciences (NCTS), Taiwan. The author thanks these institutes for their warm hospitality and Nhan-Phu Chung for insightful and stimulating discussions.

\end{document}